\documentclass[10pt]{amsart}

\makeatletter
\def\@setauthors{%
  \begingroup
  \normalsize
  \normalfont
  \centering
  \vspace{12pt}
  \authors
  \par
  \endgroup
}
\makeatother

\usepackage{scalerel,stackengine}

\usepackage{a4wide}
\usepackage{amsmath,amsfonts,amssymb,latexsym,amsthm}
\usepackage{dsfont}
\usepackage{comment} 
\usepackage{graphicx}
\usepackage{caption} 

\usepackage[a4paper,margin=2cm]{geometry}
\usepackage{amsmath,amssymb}
\usepackage{booktabs,tabularx,array}

\newcolumntype{Y}{>{\raggedright\arraybackslash}X}

\newtheorem{theo}{Theorem}[section]

\newtheorem{lemm}[theo]{Lemma}

\newcommand{\EE}{\mathbb{E}}

\newcommand{\HH}{\mathcal{H}}

\newcommand{\bP}{\mathbb{P}}

\renewcommand{\span}{{\rm span}}
\newcommand{\1}{\mathds{1}}

\newcommand{\re}{\mathfrak{Re}}

\renewcommand{\d}{\displaystyle}
\renewcommand{\geq}{\geqslant}
\renewcommand{\leq}{\leqslant}

\DeclareRobustCommand{\cal}[1]{\mathcal{#1}}

\newcommand{\N}{\mathbb{N}}

\newcommand{\R}{\mathbb{R}}

\newcommand{\e}{\varepsilon}
\renewcommand{\epsilon}{\varepsilon}

\newcommand{\sg}{\sigma}

\begin{document}

\title[pNB, s'il vous pla\^it]{Study GRH via pNB (S'il vous pla\^it)} 

\author{\normalfont S\'ebastien \textsc{Darses}}


\address{PyxiScience, \normalfont seb.darses@gmail.com}



\maketitle


\section{Goal}

The main contribution of this short note is a question at the end of Section \ref{BS}. 

To formulate this question, we first want to make a probabilistic generalization (pNB) of the Nyman--Beurling criterion (NB) for the Riemann hypothesis (RH) {\em as flexible as
possible}. Lemma \ref{pNB-RH} is a first step. 

Let $(\Omega,\cal F,\bP)$ be a probability space. The NB criterion is an approximation problem in $H=L^2(0,\infty)$ with dilation parameters. In pNB \cite{DH21b}, the extension $H\hookrightarrow \HH = L^2(\Omega \times (0,\infty))$, motivated by Erd\H{o}s's probabilistic method, provides a huge space in which many random models of the parameters exhibit very different structures (in terms of the corresponding Gram matrices, or of the type of the approximation family, see also \cite{ADH22}). 

Second, we adapt a strategy due to Balazard \cite{Bal06} to the pNB setting. LLMs proposed random models with remarkable features in this framework. These deserve a separate detailed study.


The curious reader, whether human or machine, is then invited to tackle the
last question. 

\section{A few reminders and a new target}

Let $\mathds{1}_{\cal A}$ be the indicator function of a set $\cal A$. For $\theta>0$, we set
$\rho_\theta(x) = \left\{\theta/x\right\}$, $x>0$,
where $\left\{u\right\} = u-\lfloor u \rfloor$ is the fractional part of $u\geq 0$. The Hilbert space $H$ is endowed with $\langle f,g \rangle_H = \int_0^\infty f(t)g(t) dt$, and $\cal H$ with
$
\langle Z,Z' \rangle_\HH = \EE \int_0^\infty Z(\omega,t) Z'(\omega,t) dt$. We now write $Z(t)=Z(\omega,t)$ for a real random process. 
\smallskip

Let $\span_F\{f_\kappa, \kappa\in K\}$
be the closure of the vector space spanned by a family $(f_\kappa)_{\kappa\in K}$ in a Hilbert space $F$. We write $d_F(f,\span\{f_\kappa, \kappa\in K\})$ for the distance between $f\in F$ and $\span_F\{f_\kappa, \kappa\in K\}$. Let $k,n\in\N$. 

\smallskip

In his PhD thesis supervised by Beurling at Uppsala University, Nyman proved a criterion for RH, see \cite{Nym50,Beu55}. Its modern version is:
$\text{RH} \iff \1_{[0,1]} \in \span_H\left\{ \rho_\theta, \ 0 <\theta \leq 1 \right\}$. B\'aez-Duarte showed that $\left\{ \rho_{1/k},  k \geq 1\right\}$ is enough. See, e.g., \cite{BD05} and references therein. These criteria are based on the identity: 
\begin{equation}\label{eq:MellinFractional}
\widehat{\rho_\theta}(s)=\int_0^\infty \rho_\theta(t) t^{s-1} dt = - \theta^{s} \frac{\zeta(s)}{s}, \quad 0<\re(s)<1.
\end{equation}

An idea in \cite{DH21b} is to replace $\rho_{1/k}$ with $\rho_{X}\in \cal H$ (for a positive $X\in L^1(\Omega)$ concentrated around $1/k$, say). 


Here, we further generalize, considering instead of $\1_{[0,1]}(\cdot)$, random targets $(T_\beta(\cdot))_{\beta>0}\subset \cal H$ that can possibly interact with the arithmetic and a given positive family $(X_{k,\alpha})_{k \geq 1,\alpha>0}\subset L^1(\Omega)$ of dilations.

Define the following squared distance in $\cal H$, which can be expressed
as a quotient of Gram determinants:
\begin{equation}\label{defD}
\cal D_{n,\alpha,\beta}^2 = \inf_{(c_k)\in\R^n} \EE \int_0^\infty\left(T_\beta(t)-\sum_{k=1}^n c_{k} \left\{\frac{X_{k,\alpha}}{t}\right\}\right)^2 dt.
\end{equation}


We say here that the family $(X_{k,\alpha},T_\beta)$ satisfies the {\em probabilistic Nyman--Beurling criterion} if there exist
$(\alpha(n),\beta(n))_{n\geqslant 1}$ such that
$$\liminf_{n\to \infty} \cal D_{n,\alpha(n),\beta(n)} = 0 \qquad ({\rm pNB}).$$

Notice that under RH, infinitely many random models satisfy pNB, see \cite[Th. 2.6]{DH21b}.
\smallskip

We keep here the fractional part function for simplicity but further generalizations are possible. Concerning RH, we may generalize $\{1/t\}=-P\1_{[0,1]}(t)$ to $Pg_\delta(t)  =  \sum_{m\geq 1}g_\delta(m t) - \frac{1}{t} \int_0^{\infty} g_\delta(x)dx$, as in \cite{BD05}, where the M\"untz operator $P$ acts on suitable functions $g_\delta$ with compact supports, say $[0,c_\delta]$. 
To reach GRH with $L(\cdot,\chi)$ for a Dirichlet character $\chi$, e.g., the authors of \cite{dR07,DFMR13} generalized, again in the deterministic framework, the integer part $\lfloor x \rfloor = \sum_{k\leq x}1$ to ${\sum_{k\leq x}} \chi(k)$, among many other aspects.

\section{A broad sufficient condition} \label{sec:dilated}

For suitable models $(X_{k,\alpha},T_\beta)$ and $s \in \mathbb{C}$, set 
$\Theta_n = \Theta_{n,\alpha} = \max_{1\leq k\leq n}X_{k,\alpha}$, and, if well defined:
\begin{eqnarray*}
r_{n,\alpha,\beta}(s) & = & \max\left( \EE\left|\int_1^\infty \1_{\Theta_n \leq 1}  T_\beta(t) t^{s-1}dt\right|^2 , \EE\int_1^\infty \1_{\Theta_n \leq 1} |T_\beta(t)|^2 dt\right) \\
\cal T_{n,\alpha,\beta}(s) & = & \EE \int_0^\infty \1_{\Theta_n \leq 1} T_\beta(t) t^{s-1}dt. 
\label{nu}
\end{eqnarray*}

\begin{lemm} \label{pNB-RH}
Let $s \in \mathbb{C}$ with $\tfrac{1}{2}<\re(s)<1$. Let $(X_{k,\alpha},T_\beta)\subset L^1(\Omega,\R_{>0})\times \cal H$ be such that $r_{n,\alpha,\beta}(s)$ and $\cal T_{n,\alpha,\beta}(s)$ are well defined. Assume that $(X_{k,\alpha},T_\beta)$ satisfies {\em pNB} along some $(\alpha(n),\beta(n))_{n\geqslant 1}$ such that
\begin{eqnarray}
\lim_{n\to\infty} \ r_{n,\alpha(n),\beta(n)}(s)\ = \ 0, \label{rn}\\
\liminf_{n\to\infty} \ |\cal T_{n,\alpha(n),\beta(n)}(s)|\ > \ 0. \label{Tns}
\end{eqnarray}
Then $\zeta(s)\neq 0$.
\end{lemm}

The conditions (\ref{rn}--\ref{Tns}) are mild  since if $T_\beta(t)=\1_{[0,1]}(t)$ (NB case), then $r_n(s)=0$ and $\cal T_{n,\alpha}(s) = \bP(\Theta_n \leq 1)/s$.
In this case, (\ref{Tns}) means: $\liminf_{n\to\infty} \bP(\Theta_{n,\alpha(n)} \leq 1) \geq \nu >0$, which is essentially Assumption $(\cal P)$ in \cite[Def. 2.3]{DH21b}.
\medskip

\begin{proof}
It turns out that the NB $\Rightarrow$ RH proof can be directly adapted, putting $\1_{\Theta_n \leq 1}$ accordingly
and adapting the trick \cite[Lemme 1 \& Prop. 1]{BDBLS00} used to remove the constraint $\sum c_k \theta_k=0$ in an earlier version of NB, namely $\d \left|\sum_{k=1}^n c_k \theta_k \right|^2 =  \int_1^\infty \left( \1_{[0,1]}(t) - \sum_{k=1}^n c_k \left\{ \frac{\theta_k}{t} \right\}\right)^2 dt$, with $0<\theta_k\leq 1$.

Now, assume that pNB holds, and consider coefficients $c_k=c_{k,n,\alpha,\beta}$ such that in (\ref{defD}): 
\begin{eqnarray}\label{defD2}
\cal D_{n,\alpha,\beta}^2 = \EE \int_0^\infty \left( T_\beta(t) - \sum_{k=1}^n c_k \left\{ \frac{X_{k,\alpha}}{t} \right\}\right)^2 dt.
\end{eqnarray} 

Let $\sg=\re(s)\in (\tfrac{1}{2},1)$. Due to (\ref{eq:MellinFractional}), we can write:
\begin{eqnarray*}
\int_0^\infty \1_{\Theta_n \leq 1} \left( T_\beta(t) - \sum_{k=1}^n c_k \left\{ \frac{X_{k,\alpha}}{t} \right\}\right)t^{s-1}dt = \int_0^\infty \1_{\Theta_n \leq 1} T_\beta(t) t^{s-1}dt + \1_{\Theta_n \leq 1}\sum_{k=1}^n c_k X_{k,\alpha}^s \frac{\zeta(s)}{s}.
\end{eqnarray*}
Assuming $\zeta(s)=0$ for contradiction then yields:
\begin{equation*}
\EE \int_0^\infty \1_{\Theta_n \leq 1} \left( T_\beta(t) - \sum_{k=1}^n c_k \left\{ \frac{X_{k,\alpha}}{t} \right\}\right)t^{s-1}dt = 
\EE \int_0^\infty \1_{\Theta_n \leq 1} T_\beta(t) t^{s-1}dt= \cal T_{n,\alpha,\beta}(s).
\end{equation*}
The goal is now to bound $\cal T_{n,\alpha,\beta}(s)$ under pNB to contradict (\ref{Tns}). To do so, write the l.h.s. as $\EE \int_0^1\ +\ \EE \int_1^\infty$, in order to get, using $|\EE Y|^2 \leq \EE |Y|^2$, a bound $|\cal T_{n,\alpha,\beta}(s)|^2 \leq 2\ \EE|\int_0^1 \ldots |^2 + 2\ \EE |\int_1^\infty\ldots |^2 = 2I^2+2J^2$.
\smallskip

First, by the Cauchy-Schwarz inequality, 
\begin{eqnarray*}
\left|\int_0^1 \1_{\Theta_n \leq 1} \left( T_\beta(t) - \sum_{k=1}^n c_k \left\{ \frac{X_{k,\alpha}}{t} \right\}\right)t^{s-1}dt\right|^2 
    \leq
\int_0^1 \left( T_\beta(t) - \sum_{k=1}^n c_k \left\{ \frac{X_{k,\alpha}}{t} \right\}\right)^2 dt \int_0^1 t^{2\sigma-2}dt.
\end{eqnarray*}
Thus, from (\ref{defD2}):
\begin{eqnarray*}
    I^2 = I_{n,\alpha,\beta}^2 := \EE \left|\int_0^1 \1_{\Theta_n \leq 1} \left( T_\beta(t) - \sum_{k=1}^n c_k \left\{ \frac{X_{k,\alpha}}{t} \right\}\right)t^{s-1}dt\right|^2 \leq 
    \frac{\cal D_{n,\alpha,\beta}^2}{2\sigma-1}.
\end{eqnarray*}

Second, using $\{x\}=x$ if $0<x<1$, we obtain
\begin{eqnarray*}
    \int_1^\infty \1_{\Theta_n \leq 1} \left( T_\beta(t) - \sum_{k=1}^n c_k \left\{ \frac{X_{k,\alpha}}{t} \right\}\right)t^{s-1}dt =
    \int_1^\infty \1_{\Theta_n \leq 1}  T_\beta(t) t^{s-1}dt - 
    \int_1^\infty  \1_{\Theta_n \leq 1} \sum_{k=1}^n c_k X_{k,\alpha} t^{s-2}dt
\end{eqnarray*}
and, with $|a+b|^2\leq 2|a|^2 + 2|b|^2$,
\begin{eqnarray*}
J^2 := \EE \left|\int_1^\infty \1_{\Theta_n \leq 1} \left(T_\beta(t) - \sum_{k=1}^n c_k \left\{ \frac{X_{k,\alpha}}{t} \right\}\right)t^{s-1}dt\right|^2  
& \leq & 2\ r_{n,\alpha,\beta}(s) + \frac{2}{(1-\sg)^2} \EE \left|\1_{\Theta_n \leq 1}\sum_{k=1}^n c_k X_{k,\alpha} \right|^2.
\end{eqnarray*}
Again, we can write: 
\begin{eqnarray*}
\1_{\Theta_n \leq 1}\left|\sum_{k=1}^n c_k X_{k,\alpha} \right|^2 & = &  \int_1^\infty \1_{\Theta_n \leq 1} \left( T_\beta(t) - \sum_{k=1}^n c_k \left\{ \frac{X_{k,\alpha}}{t} \right\} -T_\beta(t)\right)^2 dt \\
    & \leq & 2 \int_1^\infty \1_{\Theta_n \leq 1} \left( T_\beta(t) - \sum_{k=1}^n c_k \left\{ \frac{X_{k,\alpha}}{t} \right\} \right)^2 dt +
    2 \int_1^\infty \1_{\Theta_n \leq 1} T_\beta(t)^2 dt.
\end{eqnarray*}
Therefore, 
$\d 
\EE \left|\1_{\Theta_n \leq 1}\sum_{k=1}^n c_k X_{k,\alpha} \right|^2
    \leq 2 \ \cal D_{n,\alpha,\beta}^2 + 2\ r_{n,\alpha,\beta}(s)$.
Finally:
$$ |\cal T_{n,\alpha,\beta}(s)|^2 \ll_\sg I^2 + J^2 \ll_\sg  \cal D_{n,\alpha,\beta}^2 + r_{n,\alpha,\beta}(s).$$ 
Since $\liminf(x_n+y_n)\leqslant\liminf x_n+\limsup y_n$, the limits in \eqref{rn} and pNB contradict (\ref{Tns}), so $\zeta(s)\neq 0$.
\end{proof}

\section{Balazard's strategy} \label{BS}

We present a strategy of Balazard \cite{Bal06}, in the more general framework where the family $\cal B_n=(e_1,\ldots,e_n)$, $e_{k}(t)=\{1/(kt)\}$, is replaced with $(e_{1,\alpha},\ldots, e_{n,\alpha})$, $e_{k,\alpha}(t)=\{X_{k,\alpha}/t\}$, and the target function $\1_{[0,1]}$ with $T_\beta \in \cal H$. 

We like this strategy for two reasons: it does not study directly the gap between $\1_{[0,1]}$ and $\cal B_n$, but rather how $\1_{[0,1]}$ ``perturbs" $\cal B_n$, and it decomposes the problem into two parts of independent interest.
Set: 
\begin{eqnarray*}
    A_n \ =\  A_{n,\alpha,\beta} & = & {\rm Gram}_{\cal H}(T_\beta, e_{1,\alpha},\ldots, e_{n,\alpha}) \\
    B_n \ =\  B_{n,\alpha} & = & {\rm Gram}_{\cal H}(e_{1,\alpha},\ldots, e_{n,\alpha}).
\end{eqnarray*}
Assume $A_n,B_n>0$ for all $n$. One has: $\d \cal D_{n,\alpha,\beta}^2 = \frac{A_{n}}{B_{n}} =  d^2_{\cal H}(T_\beta, \span(e_{1,\alpha},\ldots,e_{n,\alpha}))$. Then consider:
\begin{eqnarray*}
    \frac{A_{n}}{A_{n-1}} &= & d^2_{\cal H}\left(e_{n,\alpha}, \span(T_\beta,e_{1,\alpha},\ldots,e_{n-1,\alpha})\right) \\
    \frac{B_{n}}{B_{n-1}} &= & d^2_{\cal H}(e_{n,\alpha}, \span(e_{1,\alpha},\ldots,e_{n-1,\alpha})).
\end{eqnarray*}

Since $0< \cal D_{n,\alpha,\beta}\leq \cal D_{n-1,\alpha,\beta}$, one can write: 
\begin{eqnarray*}
    \frac{\cal D_{n,\alpha,\beta}^2}{\cal D_{n-1,\alpha,\beta}^2} = \frac{A_{n}/A_{n-1}}{B_{n}/B_{n-1}} \leq 1.
\end{eqnarray*}

The goal is to figure out good models $(X_{k,\alpha}, T_\beta)$ in which:
\begin{eqnarray} \label{anbn}
   \frac{A_{n}}{A_{n-1}} \leq a_{n,\alpha,\beta}\ <\  b_{n,\alpha} \leq \frac{B_{n}}{B_{n-1}}.
\end{eqnarray}
Then write $a_{n,\alpha,\beta} \leq  (1-\e_{n,\alpha,\beta}) b_{n,\alpha}$ with $0<\e_{n,\alpha,\beta}<1$. Thus
\begin{eqnarray*} \label{epsn}
    \frac{\cal D_{n,\alpha,\beta}^2}{\cal D_{n-1,\alpha,\beta}^2} & \leq & \frac{a_{n,\alpha,\beta}}{b_{n,\alpha}} \ \leq \  1-\e_{n,\alpha,\beta}, \\
 \cal D_{n,\alpha,\beta}^2 & \leq & \cal D_{1,\alpha,\beta}^2 \prod_{k=2}^n (1-\e_{k,\alpha,\beta}) .
\end{eqnarray*}

For fixed $\alpha,\beta$, if $\sum_k \e_{k,\alpha,\beta}=\infty$, then $\lim_{n\to\infty} \cal D_{n,\alpha,\beta}=0$. With no parameters $\alpha,\beta$, this is the approach of \cite{Bal06} where the author tackles the study of $B_n/B_{n-1}$ in the deterministic case $\cal B_n$.

If $\sum_k \e_{k,\alpha,\beta}<\infty$, we might still have:
\begin{eqnarray} \label{liminf2}
 \liminf_{n\to\infty}\  \|T_{\beta(n)}\|_{\cal H}^2 \prod_{k=2}^n \left(1-\e_{k,\alpha(n),\beta(n)}\right) = 0,
\end{eqnarray}
which would imply pNB, since $\cal D_{1,\alpha,\beta}\leq \|T_\beta\|_{\cal H}$. Below, all limits are taken along the same $(\alpha(n),\beta(n))_{n\geq 1}$.
\medskip

Test your favorite models (varying the correlations among the $X_{k,\alpha}$'s and with the target, their concentration around $1/k$, among many other things). Could you then, {\em s'il vous plaît}, answer the 
\bigskip

{\bf Question.} {\em Does there exist a model $(X_{k,\alpha}, T_\beta)$ satisfying, unconditionally, for all $s \in \mathbb{C}$ with $\tfrac{1}{2}<\re(s)<1$, (\ref{rn}--\ref{Tns})  and (\ref{anbn}--\ref{liminf2})?}
\bigskip


\subsection*{Acknowledgement} I am very grateful to François Alouges, Erwan Hillion and Joseph Najnudel for inspiring discussions and for their support over many years. I also thank a lot Giovanni Peccati for a first test with Astra 6.2 (OpenAI), which led to a slight but important reformulation of the question.

Opus 5.5 (Anthropic) made several helpful comments and corrections.

\end{document}